\documentclass[11pt,reqno]{amsart}
\usepackage[T1]{fontenc}
\usepackage[utf8]{inputenc}
\usepackage{lmodern}
\usepackage{amsmath,amssymb,mathtools}
\usepackage{graphicx}
\usepackage{booktabs}
\usepackage{placeins}
\usepackage{enumitem}
\usepackage{subcaption}
\usepackage{hyperref}
\usepackage{microtype}

\hypersetup{hidelinks}
\graphicspath{{Pics/}}

\newcommand{\RR}{\mathbb{R}}

\newcommand{\Ahat}{\widehat{A}}
\newcommand{\Ucur}{U_{\mathrm{cur}}}
\newcommand{\norm}[1]{\left\lVert #1\right\rVert}

\newcommand{\Range}{\operatorname{range}}
\newcommand{\trace}{\operatorname{trace}}
\newcommand{\argmin}{\operatorname*{arg\,min}}

\newtheorem{theorem}{Theorem}[section]
\newtheorem{proposition}[theorem]{Proposition}

\theoremstyle{remark}

\theoremstyle{definition}
\newtheorem{algorithm}{Algorithm}

\makeatletter
\renewcommand\paragraph{\@startsection{paragraph}{4}{\z@}{.6\baselineskip\@plus.2\baselineskip}{-\fontdimen2\font}{\normalfont\itshape}}
\makeatother

\title{Fast on-the-fly error estimation for low-rank approximation}
\author{Per-Gunnar Martinsson}
\address{Department of Mathematics and the Oden Institute\\ The University of Texas at Austin}
\email{pgm@oden.utexas.edu}
\author{Yuji Nakatsukasa}
\address{Mathematical Institute, University of Oxford}
\email{yuji.nakatsukasa@maths.ox.ac.uk}
\date{December 29, 2026}

\begin{document}
\begin{abstract}
This paper describes a fast randomized method for estimating the
Frobenius-norm error of a low-rank approximation before its factors
have been fully computed. Applications include adaptive rank selection
and screening inexpensive but potentially unreliable approximation schemes.
The method assesses how well $\operatorname{ran}(F)$ captures
$\operatorname{ran}(A)$ for a tall matrix $F$ obtained, for instance,
by randomized range finding or by sampling columns of $A$.
A small independent Gaussian probe sample $AG$ is fitted to $F$
by sketched least squares, and the residual is evaluated in the original
space. For $F$ of size $m\times r$, a fast sketch reduces the cost after
acquiring $AG$ from $O(mr^2)$ for orthogonalization to nearly $O(mr)$
plus a small least-squares solve. Since orthogonal projection minimizes
the residual norm for the given probes, the usual upper confidence bound
on the error remains valid regardless of the quality of the sketch.
If columns are added to \(F\) independently of the probes, the same
probes can be used to test a fixed tolerance at every step, with the
same confidence guarantee as for a single check.
Measuring the residual in the sketch
alone is cheaper, but its reliability depends on the sketch.
For generalized Nystr\"om and CUR approximations, available samples
can be reused to estimate the error. Numerical experiments illustrate
the accuracy of the estimates and demonstrate substantial savings
when candidate spaces are inexpensive to construct or are checked repeatedly.
\end{abstract}

\maketitle

\section{Introduction}\label{sec:intro}

Many algorithms for low-rank approximation of a matrix
$A\in\RR^{m\times n}$ start by constructing a tall matrix
$F\in\RR^{m\times r}$, with $r\ll m,n$, whose columns
approximately span $\Range(A)$. For instance, $F$ may be
a randomized sketch $F=A\Omega$, where $\Omega$ is a tall, thin random
matrix \cite{LibertyWoolfeMartinssonRokhlinTygert2007,HalkoMartinssonTropp2011},
or a sample of columns $F=A(:,J)$, as in an interpolative decomposition
\cite{GuEisenstat1996,DongMartinsson2023}. Before proceeding with the
factorization, we would like to know how well $\Range(F)$ captures
$\Range(A)$. More precisely, we wish to estimate the error
\begin{equation}
\label{eq:defe}
e=\norm{A-P_FA}_F=\min_{X\in\RR^{r\times n}}\norm{A-FX}_F,
\end{equation}
where $P_F$ is the orthogonal projector onto $\Range(F)$. The second
equality
holds because each column of $P_FA$ is the closest vector in $\Range(F)$
to the corresponding column of $A$.

An inexpensive estimate of $e$ is useful when we build $F$ a few columns
at a time and wish to stop as soon as the error falls below a prescribed
tolerance. It can also influence how we choose to construct $F$ in the
first place. For instance, sampling columns uniformly at random may
work very well for most matrices in a particular application, but
occasionally miss a localized feature. An inexpensive check of the
selected columns lets us try an inexpensive sampling strategy,
and fall back to a more expensive method only when needed.

As observed in~\eqref{eq:defe}, the projection error $e$ can be
computed by solving a least-squares problem with $m$ rows and $n$
right-hand sides. A standard technique for randomized norm estimation
allows us to replace the $n$ columns of $A$ by a small number of
random linear combinations. To see this, recall that for any
fixed matrix $B\in\RR^{m\times n}$ and a standard Gaussian random matrix
$G\in\RR^{n\times\ell}$, we have
\begin{equation}
\label{eq:basicexpectation}
\mathbb{E}\left[\frac{1}{\ell}\norm{BG}_F^2\right]=\norm{B}_F^2.
\end{equation}
In practice, even a small number of samples, say $\ell=10$, often
suffices to obtain a useful estimate of $\norm{B}_F$
\cite{Hutchinson1989,GrattonTitleyPeloquin2018,2020_acta_martinsson_tropp}.
Applying the identity (\ref{eq:basicexpectation}) with $B=A-\Ahat$ gives the familiar randomized
\emph{certificate of accuracy} for an approximation $\Ahat$
\cite{2020_acta_martinsson_tropp}. In our case, $\Ahat=P_FA$.
Drawing $G$ independently of $F$ and setting $W=AG$, we obtain the
estimate
\[
\eta_{\rm exact} := \frac{1}{\sqrt{\ell}}\norm{(A-\Ahat)G}_F
=\frac{1}{\sqrt{\ell}}\norm{W-P_FW}_F
=\frac{1}{\sqrt{\ell}}\min_N\norm{W-FN}_F.
\]
The point is that $\mathbb{E}[\eta_{\rm exact}^{2}] = e^{2}$, and that the variance in $\eta_{\rm exact}^{2}$
decreases as $1/\ell$.
If an orthonormal basis $Q$ for $\Range(F)$ is available, we need only
form $W-Q(Q^TW)$ \cite[Sec.~12]{2020_acta_martinsson_tropp}. This avoids
forming $Q^TA$. If all we have is $F$, however, computing $Q$ can itself
be expensive.

We propose to reduce the number of rows as well. Taking $S\in\RR^{s\times m}$
to be a fast sketch with $s$ a small multiple of $r$, we solve
\[
N_{\mathrm{sk}}\in\argmin_N\norm{SW-SFN}_F.
\]
We then evaluate the residual in the original space. The key observation
is that for \emph{any} choice of $N_{\mathrm{sk}}$ we have
\[
\eta_{\mathrm{fast}}=\frac{1}{\sqrt{\ell}}\norm{W-FN_{\mathrm{sk}}}_F
\ \ge\ \frac{1}{\sqrt{\ell}}\min_N\norm{W-FN}_F = \eta_{\rm exact}.
\]
Thus the multiplier used to obtain an upper confidence bound on $e$
from the ordinary estimate on the right applies equally to
$\eta_{\mathrm{fast}}$. The quality of the sketch affects only how
pessimistic the bound is.

With a fixed number of probes and a fixed number of nonzeros per column
of $S$, the cost after forming $W$ is $O(mr+r^3)$, compared with
$O(mr^2)$ for orthogonalizing $F$. The $O(r^3)$ term accounts for
the small least-squares solve. Both methods require $\ell$ applications
of $A$ to form $W$, so the savings can be particularly substantial when
$A$ admits fast matrix-vector products.

For adaptive rank selection, we show that the single-check multiplier
also controls the probability of ever accepting a space whose error
exceeds a fixed tolerance. This holds when the spaces are nested, the
sequence is constructed independently of $G$, and the same $G$ is used
throughout. We also quantify how much sketching can increase the
estimate, giving an exact mean-square formula for a Gaussian sketch.
Measuring the residual in the sketch itself saves the product
$FN_{\mathrm{sk}}$, but the reliability of the estimate then depends
on the sketch.

\paragraph{Related work.}
Several techniques for estimating errors make use of quantities
computed in the course of constructing a factorization. Blocked
randomized algorithms can maintain the residual explicitly
\cite{MartinssonVoronin2016}. When $Q$ has orthonormal columns,
$B=Q^TA$ is formed incrementally, and $\norm{A}_F$ is known, the
identity $\norm{A-QB}_F^2=\norm{A}_F^2-\norm{B}_F^2$ gives the
error at very little cost \cite{YuGuLi2018}. In adaptive randomized
range finding, a new block of samples can be used to assess the
current approximation and then incorporated into the construction
if further refinement is needed \cite{HalkoMartinssonTropp2011,SmithDoChen2026}.
Related stopping criteria have been developed for hierarchically
semiseparable matrices \cite{GormanEtAl2019}. For interpolative
decompositions based on partially pivoted LU, the residual can be
estimated from the Schur complement of the sketched matrix
\cite{PearceChenDongMartinsson2025}.

Leave-one-out estimators \cite{EpperlyTropp2024,LazzarinoPearcePritchard2026}
use no additional products with $A$. For randomized SVD, Nystr\"om,
and generalized Nystr\"om, they estimate the mean-square error of
an approximation formed by omitting one test vector or, in some
generalized Nystr\"om variants, one left and one right test vector. A different approach estimates the numerical rank of $A$
directly from a small sketch \cite{MeierNakatsukasa2024}.

Here we use a few additional products with $A$ to assess the particular
space obtained. The space can be constructed by any method independent
of the validation probes. Independent Gaussian probes are also used in
streaming low-rank approximation \cite[Sec.~6]{TroppYurtseverUdellCevher2019}.
The sketched estimate is summarized, with one choice of parameters,
in the survey \cite[Sec.~13.3]{EpperlyKressnerNakatsukasa2026}.

\paragraph{Organization of the paper.}
Section~\ref{sec:preliminaries} reviews randomized error estimation.
Section~\ref{sec:orthogonal} presents the algorithm and the one-sided
guarantees for single and repeated checks. Section~\ref{sec:sketch}
analyzes the effect of sketching and discusses the cheaper alternative
of measuring the residual in the sketch. For generalized Nystr\"om
and CUR approximations, Section~\ref{sec:oblique} shows how to evaluate
the ordinary estimate by reusing available samples.
Section~\ref{sec:experiments} presents numerical experiments.

\section{Randomized error estimation}\label{sec:preliminaries}

Suppose that we have constructed a matrix $F\in\RR^{m\times r}$ and wish
to know how well linear combinations of its columns can approximate the
columns of $A\in\RR^{m\times n}$. For instance, $F$ may be a sketch
$A\Omega$, where $\Omega\in\RR^{n\times r}$ is a tall, thin random matrix
\cite{LibertyWoolfeMartinssonRokhlinTygert2007,HalkoMartinssonTropp2011},
or a random sample $A(:,J)$ of $r$ columns of $A$
\cite{ChengGimbutasMartinssonRokhlin2005,DongMartinsson2023}. In either case, the error of
interest is
\begin{equation}
\label{eq:basic_fit}
e=\min_{X\in\RR^{r\times n}}\norm{A-FX}_F.
\end{equation}
The least-squares problem has $n$ right-hand sides. We first recall how
to estimate $e$ by solving a problem with only a few right-hand sides.

\subsection{Notation and conventions}\label{sec:framework}

We work over the real numbers. The symbol $\norm{\cdot}_F$ denotes the Frobenius norm,
$\norm{\cdot}_2$ the Euclidean or spectral norm, and $F^\dagger$ the
Moore--Penrose pseudoinverse. We write $P_F=FF^\dagger$ for the orthogonal projector
onto $\Range(F)$, without assuming that $F$ has full column rank. All algebraic
identities and inequalities below are in exact arithmetic.

Recall from Section \ref{sec:intro} that $\Ahat$ denotes the approximation being
assessed. Further, the validation
matrix is $G\in\RR^{n\times\ell}$ and its sample is $W=AG$. Unless stated
otherwise, $G$ has independent standard Gaussian entries and is independent
of the randomness used to construct the candidate approximation.
For instance, if $F=A\Omega$, the matrices $G$ and $\Omega$ are drawn
independently.

\subsection{Trace estimation}

For a fixed residual $E=A-\Ahat$, isotropic probe columns satisfy
\begin{equation}\label{eq:hutch}
\mathbb E\!\left[\frac{1}{\ell}\norm{EG}_F^2\right]
=\trace(E^TE)=\norm{E}_F^2.
\end{equation}
Gaussian and Rademacher probes both have this property
\cite{Hutchinson1989,AvronToledo2011}. The corresponding error estimate is
\begin{equation}\label{eq:eta-trace}
\eta_{\mathrm{trace}}(A,\Ahat;G)
=\frac{1}{\sqrt{\ell}}\norm{(A-\Ahat)G}_F.
\end{equation}
Only its square is unbiased. A small count such as $\ell=10$ is often
useful for a practical estimate. We return to the question of confidence
bounds in Section~\ref{sec:one-sided}.

\subsection{Orthogonal projection}\label{sec:projection}

For the problem posed in (\ref{eq:basic_fit}), the best fit to
$A$ is its orthogonal projection onto $\Range(F)$. Thus
\begin{equation}\label{eq:hmt-approx}
\Ahat=P_FA,\qquad e=\norm{(I-P_F)A}_F.
\end{equation}
Since $\Ahat G=P_FW$ is the least-squares fit of $W$ to $\Range(F)$,
the estimator \eqref{eq:eta-trace} takes the form
\begin{equation}\label{eq:hmt-ls}
\eta_{\mathrm{exact}}
=\frac{1}{\sqrt{\ell}}\norm{(I-P_F)W}_F
=\frac{1}{\sqrt{\ell}}\min_{N\in\RR^{r\times\ell}}\norm{W-FN}_F.
\end{equation}
Here and below, the subscript ``exact'' refers to the solution of the
least-squares problem. The estimate of $e$ is of course still subject
to the randomness in $G$.

If an orthonormal basis $Q$ for $\Range(F)$ is available, we need only
form $W-Q(Q^TW)$ \cite[Sec.~12]{2020_acta_martinsson_tropp}. In particular,
there is no need to form $Q^TA$. If we have only $F$, however, reducing
the number of right-hand sides from $n$ to $\ell$ leaves the cost of
factoring the $m\times r$ coefficient matrix unchanged.

\section{Fast error estimation for orthogonal projections}\label{sec:orthogonal}

\subsection{The algorithm}\label{sec:rsvd}

To reduce the number of rows in \eqref{eq:hmt-ls}, we multiply both
$F$ and $W$ from the left by a sketching matrix $S\in\RR^{s\times m}$
\cite{Sarlos2006,DrineasMahoneyMuthukrishnanSarlos2011,ClarksonWoodruff2017}.
We use the resulting small problem to find the coefficients of the fit.
We then evaluate the residual with these coefficients in the original
space, which requires only a product with $F$.

\par\medskip\noindent\begin{minipage}{\linewidth}
\begin{algorithm}[Fast error estimate]\label{alg:fast}
Given $F\in\RR^{m\times r}$ and a Gaussian probe matrix
$G\in\RR^{n\times\ell}$ drawn independently of $F$:
\begin{enumerate}[leftmargin=1.5em]
\item Form the probe sample $W=AG$.
\item Draw an independent fast sketch $S\in\RR^{s\times m}$. As an informal
      starting rule, take $s$ to be a small multiple of $r$, such as $s=4r$,
      with a small fixed probe count $\ell$.
\item Form $SF$ and $SW$, and solve
\begin{equation}\label{eq:hmt-sketched-ls}
N_{\mathrm{sk}}\in\argmin_{N\in\RR^{r\times\ell}}\norm{SFN-SW}_F.
\end{equation}
\item Evaluate the residual in the original space and return
\begin{equation}\label{eq:hmt-fast}
\eta_{\mathrm{fast}}=\frac{1}{\sqrt{\ell}}\norm{W-FN_{\mathrm{sk}}}_F.
\end{equation}
\end{enumerate}
\end{algorithm}
\end{minipage}\par\medskip
\noindent
Neither an orthonormal basis for $\Range(F)$ nor the trailing factor $Q^TA$
is needed. For example, if $S$ has a fixed number of nonzeros per column,
then for fixed $\ell$ and $s=4r$ the work after acquiring $W$ is $O(mr)$
plus $O(r^3)$ for the small solve. An orthogonal factorization of $F$
alone costs $O(mr^2)$. Section~\ref{sec:orthogonal-cost} gives a more
detailed comparison.

The small problem (\ref{eq:hmt-sketched-ls}) can be solved by QR or SVD, or by Cholesky factorization
of the normal equations when $SF$ is sufficiently well conditioned.
A further reduction in cost is possible by evaluating the residual
of the small least-squares problem directly, thereby avoiding the
final multiplication by $F$. This alternative often works well in
practice, but the reliability of the resulting estimate depends on
the quality of the sketch. We discuss this variant in
Section~\ref{sec:small-residual}.

\subsection{A deterministic observation and a one-sided guarantee}
\label{sec:one-sided}

The coefficients $N_{\mathrm{sk}}$ depend on the sketch and on how
accurately the small problem is solved. One might therefore worry that
a poor sketch could lead us to accept an inaccurate approximation.
Fortunately, since $\eta_{\mathrm{exact}}$ is obtained by minimizing
the residual over all possible coefficient matrices, an approximate
solution can only increase the estimate. Thus a poor sketch may cause
us to reject a candidate that the exact check would have accepted,
but never the reverse. The following elementary result makes this
observation precise.

\begin{proposition}[Deterministic comparison]\label{prop:deterministic}
For every $F\in\RR^{m\times r}$, $W\in\RR^{m\times\ell}$, and
$N\in\RR^{r\times\ell}$,
\begin{equation}\label{eq:pythagorean}
\norm{W-FN}_F^2
=\norm{(I-P_F)W}_F^2+\norm{P_FW-FN}_F^2.
\end{equation}
In particular, if $W=AG$ and $E=(I-P_F)A$, then, regardless of how
the fitting coefficients $N$ are obtained,
\begin{equation}\label{eq:deterministic-lower}
\eta(N):=\frac{1}{\sqrt{\ell}}\norm{W-FN}_F
\ge\eta_{\mathrm{exact}}=\frac{1}{\sqrt{\ell}}\norm{EG}_F.
\end{equation}
\end{proposition}
\begin{proof}
Write $W-FN=(I-P_F)W+(P_FW-FN)$. The columns of the first term are
orthogonal to $\Range(F)$, and those of the second belong to that space.
The Pythagorean identity gives \eqref{eq:pythagorean}.
\end{proof}

Thus an inaccurate sketch or an inexact coefficient solve can only increase
the probe residual relative to $\eta_{\mathrm{exact}}$. The projection
estimate itself may, of course, underestimate $\norm{E}_F$. How likely
is it to do so by a factor of $\tau$ or more?

For Gaussian probes the required lower-tail estimate is known in sharp
form. For any fixed residual $E=A-\Ahat$, a singular value decomposition
of $E$ turns $\norm{EG}_F^2$ into a sum of independent
$\chi^2_\ell$ variables weighted by the squared singular values of $E$.
Extremal results for such sums show that, below the mean, the lower-tail
probability is largest when all the weight is carried by a single singular
value \cite{SzekelyBakirov2003,RoostaKhorasaniSzekelyAscher2015}. See also
\cite[Sec.~8.5]{EpperlyKressnerNakatsukasa2026}. Writing
$\Psi_\ell(t)=\Pr\{\chi^2_\ell\le t\}$ for the distribution function of a
$\chi^2_\ell$ variable, we obtain, for every $\tau>1$,
\begin{equation}\label{eq:lower-tail}
\Pr\!\left\{\eta_{\mathrm{trace}}(A,\Ahat;G)<\frac{\norm{E}_F}{\tau}\right\}
\le\Psi_\ell\!\left(\frac{\ell}{\tau^2}\right),
\end{equation}
with equality when $E$ has rank one. Earlier small-sample bounds are given in
\cite{GrattonTitleyPeloquin2018}.

Applying \eqref{eq:lower-tail} to $\Ahat=P_FA$ and using
Proposition~\ref{prop:deterministic} gives the following guarantee for any
choice of fitting coefficients.

\begin{theorem}[One-sided certificate]\label{thm:one-sided}
Let $A$ be fixed, let $F$ be constructed independently of a standard Gaussian
$G\in\RR^{n\times\ell}$, and set $W=AG$, $E=(I-P_F)A$. For any coefficient
matrix $N$, possibly depending on $F$, $G$, and additional randomness, and any
$\tau>1$,
\begin{equation}\label{eq:one-sided}
\Pr\!\left\{\norm{E}_F>\tau\eta(N)\right\}
\le \Psi_\ell\!\left(\frac{\ell}{\tau^{2}}\right),
\end{equation}
where $\Psi_\ell$ is the distribution function of a $\chi^2_\ell$ variable.
In particular, if $0<\delta\le1/2$ and
\begin{equation}\label{eq:one-sided-samples}
\tau\ge\tau_{\ell,\delta}:=\sqrt{\frac{\ell}{\chi^2_{\ell,\delta}}},
\qquad \Psi_\ell\bigl(\chi^2_{\ell,\delta}\bigr)=\delta,
\end{equation}
then $\tau\eta(N)$ is an upper bound on $\norm{E}_F$ with probability at
least $1-\delta$. The bound \eqref{eq:one-sided} is attained when $E$ has rank
one and $N=F^\dagger W$. No subspace-embedding assumption on $S$ is needed.
\end{theorem}
\begin{proof}
Condition on $F$. The residual $E$ is then fixed and independent of $G$.
For $E\ne0$, the lower-tail bound \eqref{eq:lower-tail} gives
\[
\Pr\!\left\{\frac{\norm{EG}_F}{\sqrt{\ell}}
<\frac{\norm{E}_F}{\tau}\,\middle|\,F\right\}
\le\Psi_\ell\!\left(\frac{\ell}{\tau^{2}}\right).
\]
By Proposition~\ref{prop:deterministic}, the failure event in
\eqref{eq:one-sided} is contained in this lower-tail event, for every realization
of the coefficient computation. Averaging over $F$ proves the claim. If $E=0$
the failure event is empty. Since the median of $\chi^2_\ell$ is smaller than
$\ell$, the quantile $\chi^2_{\ell,\delta}$ is smaller than $\ell$ for
$\delta\le1/2$, so $\tau_{\ell,\delta}>1$; the second assertion then follows
because $\Psi_\ell$ is increasing. For the case of equality,
$\eta(F^\dagger W)=\eta_{\mathrm{exact}}$ and \eqref{eq:lower-tail} holds with
equality for a residual of rank one.
\end{proof}

\begin{table}[!htb]
\centering
\small
\begin{tabular}{l rrrrrr}
\toprule
 & $\ell=5$ & $\ell=10$ & $\ell=20$ & $\ell=30$ & $\ell=50$ & $\ell=100$ \\
\midrule
$\delta=0.05$  & 2.09 & 1.59 & 1.36 & 1.27 & 1.20 & 1.13 \\
$\delta=0.01$  & 3.00 & 1.98 & 1.56 & 1.42 & 1.30 & 1.19 \\
$\delta=0.001$ & 4.88 & 2.60 & 1.84 & 1.61 & 1.42 & 1.27 \\
\bottomrule
\end{tabular}
\caption{The multiplier $\tau_{\ell,\delta}$ of
\eqref{eq:one-sided-samples}, rounded to two decimal places. With $\ell$ Gaussian probes,
$\tau_{\ell,\delta}\,\eta(N)$ is an upper bound on the error with probability
at least $1-\delta$.}
\label{tab:multipliers}
\end{table}

Table~\ref{tab:multipliers} lists representative values of $\tau_{\ell,\delta}$.
For an absolute tolerance $t$, we accept the candidate if
$\tau_{\ell,\delta}\,\eta_{\mathrm{fast}}\le t$. The probability of
accepting a candidate with $\norm{(I-P_F)A}_F>t$ is at most $\delta$,
regardless of the quality of the sketch. Any subsequent rank truncation
introduces its own approximation error.

\subsection{Repeated checks}\label{sec:repeated}

In adaptive rank determination, we may append columns to $F$ in blocks
and check the error after each addition. If we plan to perform at most
$J$ checks, a union bound suggests assigning a failure probability of
$\delta/J$ to each. Can we use the less conservative multiplier
$\tau_{\ell,\delta}$ throughout, even if we do not know in advance how
many checks will be needed?

For nested spaces independent of the probes and a fixed tolerance, the
answer is yes, provided we reuse the same sample $W$. As the space grows,
the best fit to this particular $W$ can only improve, even if the
sketched fits fluctuate from one check to the next.

\begin{proposition}[Repeated checks]\label{prop:repeated}
Let $G$ be standard Gaussian and fix $0<\delta\le1/2$.
Suppose that $\Range(F_1)\subseteq\Range(F_2)\subseteq\cdots$ and the
entire candidate sequence is independent of the validation matrix $G$.
For a fixed tolerance $t>0$, accept only when
$\tau_{\ell,\delta}\eta_j\le t$, where
$\eta_j=\norm{W-F_jN_j}_F/\sqrt\ell$ and $W=AG$ is reused.
The probability of ever accepting a candidate with projection error
greater than $t$ is at most $\delta$, without dividing $\delta$ by the
number of checks.
\end{proposition}
\begin{proof}
Condition on the candidate sequence and write $P_j=P_{F_j}$.
Both $e_j=\norm{(I-P_j)A}_F$ and
$p_j=\norm{(I-P_j)W}_F/\sqrt\ell$ are nonincreasing.
For a finite sequence, let $j_*$ be the last index with $e_{j_*}>t$,
if one exists.
Conditioning on the candidate sequence fixes $j_*$
independently of $G$.
Acceptance at any bad index $j$ implies
\[
p_{j_*}\le p_j\le\eta_j\le
\frac{t}{\tau_{\ell,\delta}}
<\frac{e_{j_*}}{\tau_{\ell,\delta}}.
\]
The lower-tail bound \eqref{eq:lower-tail} gives the claim. Applying the
argument to every finite prefix also covers an unbounded number of checks.
\end{proof}

The proposition controls false acceptance at a fixed tolerance. For
simultaneous confidence bounds at $J$ ranks, or for nonnested candidates
independent of $G$, we can use $\tau_{\ell,\delta/J}$ by a union bound.
If validation guides candidate construction, as in IterativeCUR
\cite{PritchardParkNakatsukasaMartinsson2025}, one option is to use fresh
independent probes and allocate the failure probability across checks.
For a relative tolerance we also need to know or bound $\norm{A}_F$.

\section{The effect of the least-squares sketch}\label{sec:sketch}

The one-sided guarantee of Theorem~\ref{thm:one-sided} holds
regardless of the quality of the least-squares sketch. However,
a poor sketch may lead to an unduly pessimistic estimate, causing
us to reject an approximation that meets the prescribed tolerance.
We therefore ask how much larger $\eta_{\mathrm{fast}}$ can be
than $\eta_{\mathrm{exact}}$. We first give a worst-case bound
for a fixed sketch, and then compute the mean-square inflation
for a Gaussian sketch, which provides a useful guide to the
choice of $s$.

\subsection{Sketch size and control of conservatism}\label{sec:tightness}

Every column of $W-FN$ belongs to the same subspace
\[
\mathcal U=\Range([F\;W]),\qquad \dim\mathcal U\le d:=r+\ell.
\]
If $S$ approximately preserves lengths on $\mathcal U$, then the
sketched problem measures the residual accurately for \emph{every}
choice of $N$, including the minimizer computed from the sketch itself.
We say that $S$ embeds $\mathcal U$ with distortion
$0<\varepsilon_{\mathrm{sk}}<1$ if
\begin{equation}\label{eq:embedding}
(1-\varepsilon_{\mathrm{sk}})\norm{v}_2^2
\le \norm{Sv}_2^2
\le (1+\varepsilon_{\mathrm{sk}})\norm{v}_2^2
\qquad (v\in\mathcal U).
\end{equation}

\begin{proposition}[Effect of the least-squares sketch]\label{prop:sketch-upper}
Let the columns of $Q_{\mathcal U}$ form an orthonormal basis of
$\mathcal U=\Range([F\;W])$. Suppose that $SQ_{\mathcal U}$ has full column
rank, let
\[
\kappa=\frac{\sigma_{\max}(SQ_{\mathcal U})}{\sigma_{\min}(SQ_{\mathcal U})}
\]
be its condition number, and let $N_{\mathrm{sk}}$ be an exact minimizer in
\eqref{eq:hmt-sketched-ls}. Then
\begin{equation}\label{eq:sketch-upper}
\eta_{\mathrm{exact}}\le\eta_{\mathrm{fast}}
\le\frac{1}{2}\left(\kappa+\frac{1}{\kappa}\right)\eta_{\mathrm{exact}}.
\end{equation}
In particular, if $S$ satisfies \eqref{eq:embedding} on $\mathcal U$, then
\begin{equation}\label{eq:sketch-upper-eps}
\eta_{\mathrm{fast}}
\le\frac{\eta_{\mathrm{exact}}}{\sqrt{1-\varepsilon_{\mathrm{sk}}^2}}.
\end{equation}
\end{proposition}
\begin{proof}
Let $R_0=(I-P_F)W$, $D=FN_{\mathrm{sk}}-P_FW$, and
$T=W-FN_{\mathrm{sk}}=R_0-D$. Orthogonality gives
\begin{equation}\label{eq:residual-orthogonality}
\norm{T}_F^2=\norm{R_0}_F^2+\norm{D}_F^2,
\qquad \langle D,T\rangle_F=-\norm{D}_F^2,
\end{equation}
where $\langle X,Y\rangle_F=\trace(X^TY)$.
The normal equations for the sketched problem imply
$\langle SD,ST\rangle_F=0$.

Let $\lambda_{\max}\ge\lambda_{\min}>0$ be the extreme eigenvalues of
$Q_{\mathcal U}^TS^TSQ_{\mathcal U}$, so that
$\kappa^2=\lambda_{\max}/\lambda_{\min}$, and set
\[
\alpha=\frac{2}{\lambda_{\max}+\lambda_{\min}},
\qquad
\gamma=\frac{\kappa^2-1}{\kappa^2+1}<1 .
\]
Since the eigenvalues of $\alpha Q_{\mathcal U}^TS^TSQ_{\mathcal U}$
lie in $[1-\gamma,1+\gamma]$, expressing $D$ and $T$ in the basis
$Q_{\mathcal U}$ gives
\[
\norm{D}_F^2
=\bigl|\langle D,T\rangle_F-\alpha\langle SD,ST\rangle_F\bigr|
\le\gamma\norm{D}_F\norm{T}_F.
\]
Thus $\norm{D}_F\le\gamma\norm{T}_F$, a form of Wielandt's inequality.
By \eqref{eq:residual-orthogonality},
\[
\norm{R_0}_F\le\norm{T}_F\le
(1-\gamma^2)^{-1/2}\norm{R_0}_F
=\tfrac12(\kappa+\kappa^{-1})\norm{R_0}_F.
\]
This proves \eqref{eq:sketch-upper}. Under \eqref{eq:embedding},
$1-\varepsilon_{\mathrm{sk}}\le\lambda_{\min}\le\lambda_{\max}
\le1+\varepsilon_{\mathrm{sk}}$, so $\gamma\le\varepsilon_{\mathrm{sk}}$.
\end{proof}

The usual residual bound for sketch-and-solve least squares
\cite{Sarlos2006,DrineasMahoneyMuthukrishnanSarlos2011} has a prefactor of the
form $1+O(\varepsilon_{\mathrm{sk}})$. The second-order dependence in
\eqref{eq:sketch-upper-eps} is also established in
\cite[Thm.~C.2]{Epperly2025}.

To obtain \eqref{eq:embedding} with probability at least $1-\delta_{\mathrm{sk}}$,
we may condition on $F,G$ and draw $S$ independently. A Gaussian sketch
with independent $\mathcal N(0,1/s)$ entries requires only
$s=O(\varepsilon_{\mathrm{sk}}^{-2}(d+\log(1/\delta_{\mathrm{sk}})))$
rows but is expensive to apply. Sparse embeddings trade rows for
nonzeros per column \cite{ClarksonWoodruff2017}.
For an OSNAP sketch \cite{cohen2016nearly} with $q$ nonzeros per
column, it suffices to take
\begin{equation}\label{eq:sparse-parameters}
s=O\!\left(\varepsilon_{\mathrm{sk}}^{-2}d
\log\frac{2d}{\delta_{\mathrm{sk}}}\right),
\qquad
q=O\!\left(\varepsilon_{\mathrm{sk}}^{-1}
\log\frac{2d}{\delta_{\mathrm{sk}}}\right).
\end{equation}
The practical choice
$s=4r$, $q=4$ used below falls outside these worst-case guarantees.

\subsection{Mean-square inflation}\label{sec:mean-square}

To see what to expect in a typical fit, we now fix $F$ and $W$ and
average over the fitting sketch $S$. For a Gaussian sketch the mean
square can be calculated exactly.

\begin{proposition}[Expected inflation for a Gaussian sketch]
\label{prop:expected-inflation}
Let $F$ and $W$ be fixed, let $\rho=\operatorname{rank}(F)$, and let
$S\in\RR^{s\times m}$ have independent centered Gaussian entries of equal
variance, with $s\ge\rho+2$. Let $N_{\mathrm{sk}}$ be any minimizer in
\eqref{eq:hmt-sketched-ls}. Then
\begin{equation}\label{eq:expected-inflation}
\mathbb E\bigl[\eta_{\mathrm{fast}}^2\bigr]
=\frac{s-1}{s-\rho-1}\,\eta_{\mathrm{exact}}^2 .
\end{equation}
\end{proposition}
\begin{proof}
The fitted matrix $FN_{\mathrm{sk}}$ is unchanged if $S$ is rescaled, so take
the entries of $S$ to be standard Gaussian. Let the columns of
$Q\in\RR^{m\times\rho}$ form an orthonormal basis of $\Range(F)$ and those of
$Q_\perp$ an orthonormal basis of its orthogonal complement, and set
$Z=Q_\perp^TW$, so that $(I-P_F)W=Q_\perp Z$. Almost surely $SQ$ has full
column rank. Every minimizer then has the same fitted matrix
$FN_{\mathrm{sk}}=Q(SQ)^\dagger SW$, and since $(SQ)^\dagger SQ=I$,
\[
D:=FN_{\mathrm{sk}}-P_FW=Q(SQ)^\dagger(SQ_\perp)Z .
\]
By rotational invariance, $SQ$ and $SQ_\perp$ are independent standard
Gaussian matrices. Conditioning on $SQ$ gives
$\mathbb E\norm{D}_F^2=\mathbb E\norm{(SQ)^\dagger}_F^2\,\norm{Z}_F^2$, and
$\mathbb E\norm{(SQ)^\dagger}_F^2=\rho/(s-\rho-1)$
\cite[Prop.~10.2]{HalkoMartinssonTropp2011}. Since
$\norm{Z}_F=\norm{(I-P_F)W}_F$, the identity \eqref{eq:pythagorean} yields
\eqref{eq:expected-inflation}.
\end{proof}

The identity \eqref{eq:expected-inflation} is the standard formula for the
expected residual of Gaussian sketch-and-solve
\cite[Lem.~2.1]{BartanPilanci2020}; see also \cite{AhfockAstleRichardson2021}
and \cite[Thm.~2.5]{EpperlyKressnerNakatsukasa2026}. When $F$ has full column
rank, the root-mean-square inflation of the estimate relative to the exact
projection probe is therefore
\begin{equation}\label{eq:inflation-factor}
c(s,r)=\sqrt{\frac{s-1}{s-r-1}}\approx\sqrt{\frac{s}{s-r}},
\end{equation}
so that for large $r$ the inflation is about $1.41$ for $s=2r$, $1.15$
for $s=4r$, and $1.07$ for $s=8r$. These are root-mean-square factors.
We use $c(s,r)$ as a guide to choosing $s$. Dividing $\eta_{\mathrm{fast}}$ by this factor could bring it
below $\eta_{\mathrm{exact}}$ and invalidate the one-sided guarantee.

For sparse sketches the Gaussian formula is a useful heuristic
\cite[Sec.~3.1]{EpperlyKressnerNakatsukasa2026}. We compare it with
the observed inflation in Section~\ref{sec:accuracy}.

\subsection{A two-sided probabilistic bound}\label{sec:two-sided}

To compare $\eta_{\mathrm{fast}}$ with the true error, we also need
to account for the variability of the probes. Under the hypotheses of
Theorem~\ref{thm:one-sided}, take $0<\varepsilon_{\mathrm{mc}},\delta_{\mathrm{mc}}<1$
and $\ell\ge8\varepsilon_{\mathrm{mc}}^{-2}\log(2/\delta_{\mathrm{mc}})$.
Conditional on $F$, the Gaussian trace bound applied to $E^TE$
\cite[Thm.~3]{RoostaKhorasaniAscher2015} gives
$|\eta_{\mathrm{exact}}^2-\norm{E}_F^2|\le\varepsilon_{\mathrm{mc}}\norm{E}_F^2$
with probability at least $1-\delta_{\mathrm{mc}}$.

Suppose $S$ is independent of $F,G$ and, on any fixed subspace of
dimension at most $r+\ell$, is injective with condition number at most
$\kappa_{\mathrm{sk}}$ with probability at least $1-\delta_{\mathrm{sk}}$.
Conditioning on $F,G$ lets us apply this assumption to $\mathcal U$.
For an exact minimizer of \eqref{eq:hmt-sketched-ls},
Proposition~\ref{prop:sketch-upper} and a union bound now give
\begin{equation}\label{eq:combined-bound}
\Pr\!\left\{
\sqrt{1-\varepsilon_{\mathrm{mc}}}\norm{E}_F
\le\eta_{\mathrm{fast}}
\le\tfrac12\bigl(\kappa_{\mathrm{sk}}+\kappa_{\mathrm{sk}}^{-1}\bigr)
\sqrt{1+\varepsilon_{\mathrm{mc}}}\,\norm{E}_F
\right\}
\ge1-\delta_{\mathrm{mc}}-\delta_{\mathrm{sk}}.
\end{equation}

\subsection{Measuring the residual in the sketch}\label{sec:small-residual}

Once we have solved the small least-squares problem, the only remaining
operation involving the tall matrix $F$ is the product $FN_{\mathrm{sk}}$. We can save this product by using
the residual of the small problem,
\[
\eta_{\mathrm{raw}}=\frac{\norm{SW-SFN_{\mathrm{sk}}}_F}{\sqrt{\ell}}.
\]
Unlike $\eta_{\mathrm{fast}}$, this quantity depends on the scaling of $S$.
We assume the normalization $\mathbb E\,\norm{Sv}_2^2=\norm{v}_2^2$ for every
fixed $v$, which holds for the Gaussian sketch below and for the sparse sign
sketches of Section~\ref{sec:experiments}.
For fixed $F,W$, a sketch with independent $\mathcal N(0,1/s)$ entries, and
$\rho=\operatorname{rank}(F)<s$, an exact least-squares fit gives
\[
\mathbb E_S[\eta_{\mathrm{raw}}^2]
=\frac{s-\rho}{s}\eta_{\mathrm{exact}}^2.
\]
With the notation of the proof of Proposition~\ref{prop:expected-inflation},
$SQ_\perp Z$ is independent of
$SQ$, and the fitted residual is its projection onto the
$(s-\rho)$-dimensional complement of $\Range(SQ)$. This suggests the correction
\begin{equation}\label{eq:small-residual}
\eta_{\mathrm{small}}=\sqrt{\frac{s}{s-\rho}}\,\eta_{\mathrm{raw}}.
\end{equation}
We call $\eta_{\mathrm{small}}$ the \emph{sketch-space estimate}. Its square
is unbiased for $\eta_{\mathrm{exact}}^2$ in the Gaussian case.
For sparse sketches the correction is heuristic. Neither estimate has
the deterministic lower bound of Proposition~\ref{prop:deterministic}.
Instead, minimizing \eqref{eq:embedding} over the fitting coefficients
after summing over the columns of $W-FN$ gives
\[
\sqrt{1-\varepsilon_{\mathrm{sk}}}\,\eta_{\mathrm{exact}}
\le\eta_{\mathrm{raw}}
\le\sqrt{1+\varepsilon_{\mathrm{sk}}}\,\eta_{\mathrm{exact}}.
\]

\subsection{Computational cost and practical considerations}\label{sec:orthogonal-cost}

For a sparse sketch with at most $q$ nonzeros per column and $s\ge r$, the
additional work \emph{given $F$ and $W$} is
\begin{equation}\label{eq:certificate-cost}
O\bigl(qm(r+\ell)+sr^2+sr\ell+mr\ell\bigr).
\end{equation}
The terms account respectively for applying $S$, factoring $SF$, solving for
the $\ell$ right-hand sides, and evaluating the full-space residual. With fixed
$q,\ell$ and $s=O(r)$ this becomes $O(mr+r^3)$, and hence $O(mr)$ when
$m\gtrsim r^2$. Provable parameter choices such as
\eqref{eq:sparse-parameters} retain the corresponding logarithmic and
accuracy factors. Measuring the residual in the sketch replaces the
last term in \eqref{eq:certificate-cost} by $O(sr\ell)$.

Constructing an orthonormal basis $Q$ from $F$ and evaluating $W-Q(Q^TW)$
costs $O(mr^2+mr\ell)$. If $Q$ is available, only the second term remains.
Both checks require $W=AG$, at a cost of $\ell$ applications of $A$ or
$O(mn\ell)$ operations for dense $A$.

The one-sided guarantee allows arbitrary fitted coefficients, even for
rank-deficient $F$. Cholesky is inexpensive, but forming the normal
equations squares the condition number of $SF$. When ill-conditioning or rank
deficiency is likely, we recommend checking the conditioning and switching
to rank-revealing QR or an SVD if needed. At accuracies near working
precision, roundoff in $W-FN$ itself may become significant.

\section{Generalized Nystr\"om and CUR}\label{sec:oblique}

For $\Ahat=FM$, the trailing factor $M$ enters the ordinary probe
estimator only through the product $MG$. With $W=AG$,
\begin{equation}\label{eq:generic-probe}
\eta_{\mathrm{trace}}(A,\Ahat;G)
=\frac{1}{\sqrt{\ell}}\norm{W-FN_\star}_F,\qquad N_\star=MG.
\end{equation}
For generalized Nystr\"om and cross-approximation CUR we can compute
$N_\star$ exactly from a small core problem and a row sketch or row
sample of $W$. The Gaussian lower-tail bound \eqref{eq:lower-tail}
applies with $E=A-\Ahat$ whenever $\Ahat$ is independent of $G$.

\subsection{Generalized Nystr\"om}\label{sec:gn}

Given column and row sketches $X\in\RR^{n\times r}$ and
$Y\in\RR^{m\times p}$, generalized Nystr\"om forms
\begin{equation}\label{eq:gn-approx}
\Ahat=(AX)(Y^TAX)^\dagger(Y^TA).
\end{equation}
Instead of forming the trailing factor
$(Y^TAX)^\dagger(Y^TA)$, use the small core to compute
\begin{equation}\label{eq:gn-N}
N_\star=(Y^TAX)^\dagger Y^TW,
\qquad
\eta_{\mathrm{trace}}=\frac{\norm{W-(AX)N_\star}_F}{\sqrt{\ell}}.
\end{equation}
Indeed, $(AX)N_\star=\Ahat G$ exactly. The work after acquiring $W$
consists of applying $Y^T$, solving with the core, and a thin product with
$AX$. The same core inverse or regularization used in \eqref{eq:gn-approx}
must also be used in the certificate. If $Y^TA$ is already stored, as it is once the
approximation itself has been formed \cite{Nakatsukasa2020}, evaluating
$(Y^TA)G$ may be cheaper.

For symmetric $A\succeq0$, taking $X=Y=\Omega$ gives the usual
positive semidefinite Nystr\"om approximation \cite{tropp2023randomized}.

\subsection{CUR with cross approximation}\label{sec:cur}

For row and column index sets $I,J$, consider
\[
\Ahat=C\Ucur R,\qquad C=A(:,J),\qquad R=A(I,:),\qquad
\Ucur=A(I,J)^\dagger.
\]
The restriction of the probe sample to the selected rows satisfies
$W(I,:)=RG$. Thus the certificate can be evaluated as
\begin{equation}\label{eq:cur-fast}
\eta_{\mathrm{trace}}
=\frac{\norm{W-C\bigl(\Ucur W(I,:)\bigr)}_F}{\sqrt{\ell}}.
\end{equation}
This is exactly the ordinary estimator based on
$W-C\bigl(\Ucur(RG)\bigr)$, but avoids the product $RG$, at cost
$O(n|I|\ell)$ for dense $R$. Neither implementation needs to form the
full CUR approximation. The certificate assesses the
\emph{actual} approximation: inaccurate row selection can spoil CUR even
when the chosen columns span a good space
\cite{DongMartinsson2023,park2025accuracy}.

\paragraph{Best-fit CUR.}
For fixed $C$ and $R$, the best-fit core is
$\Ucur=C^\dagger A R^\dagger$. With $P_C=CC^\dagger$ and
$\Pi_R=R^\dagger R$, orthogonality gives
\begin{equation}\label{eq:cur-best-bound}
\norm{A-P_CA\Pi_R}_F^2
\le\norm{(I-P_C)A}_F^2+\norm{A(I-\Pi_R)}_F^2.
\end{equation}
Both terms on the right are orthogonal-projection errors, one for
$A$ and one for $A^T$. Applying the method of Section~\ref{sec:orthogonal}
on both sides gives a certificate without computing the core. If
$\eta_C$ and $\eta_R$ are the two fitted probe residuals, then
$\tau\sqrt{\eta_C^2+\eta_R^2}$ bounds its error with failure probability
at most $2\Psi_\ell(\ell/\tau^2)$. This variant requires probe products
with both $A$ and $A^T$, unlike the cross-CUR formula above.

\section{Numerical experiments}\label{sec:experiments}

We first examine the accuracy of the estimates and the cost of a single
check when $F$ and $W$ are given. We then include the cost of obtaining
these matrices and consider repeated checks as the candidate space grows.
A final comparison illustrates the cost of completing a QB factorization
before checking its accuracy.

The \emph{exact} check evaluates $\eta_{\mathrm{exact}}$ using an
orthogonal factorization. The \emph{full-space} and \emph{sketch-space}
checks both fit the probe sample by sketched least squares. They differ
in where the residual is evaluated, giving $\eta_{\mathrm{fast}}$ and
$\eta_{\mathrm{small}}$, respectively. All three estimates use the same
probes in each comparison.

Validation probes are Gaussian and independent of the candidate construction.
Unless stated otherwise, $\ell=10$ and the fitting sketch has $s=4r$ rows and
$q=4$ distinct, uniformly chosen nonzero positions per column, with independent
signs and magnitude $q^{-1/2}$.

All computations use MATLAB R2026b on an Intel Core i7-8700K with six
computational threads. We avoided power-of-two row counts in timings
because tall-by-thin products were several times slower at these sizes
on this workstation. We varied the order of the methods after warm-up
and report medians, summing costs within each repetition.

The small least-squares problems are solved through the normal equations
using Cholesky, including Gram-matrix formation in the solve time. The
deliberately poor sketches in Section~\ref{sec:accuracy} instead use
MATLAB's rank-revealing solver \texttt{lsqminnorm}; the cached QR-update variants in the repeated-check
experiment use small QR factorizations. Comparisons with rank-revealing solves on the same inputs gave
relative changes below $7\times10^{-8}$ in the estimates. For the FFT
examples, the rank-revealing solve was about $2$--$15$ times as expensive as
Cholesky. Timings exclude condition estimation.

\subsection{Accuracy and sketch inflation}\label{sec:accuracy}

How much of the variation in the estimate comes from the probes, and
how much from sketching the least-squares problem? To separate the two
effects, we vary $G$ and $S$ in turn.

We use four $2048\times2048$ matrices $A=U\Sigma V^T$ with $512$ nonzero
singular values. With $j=0,\ldots,511$, the spectra are
\[
\begin{array}{ll}
\text{geometric:}&\sigma_{j+1}=2^{-j/32},\\
\text{algebraic:}&\sigma_{j+1}=(1+j)^{-3/4},\\
\text{knee:}&\sigma_{j+1}=1\ \text{for }j<128,\quad
                        \sigma_{j+1}=0.003\ \text{otherwise}.
\end{array}
\]
The fourth, \emph{aligned}, family has the geometric spectrum and coordinate
left singular vectors; the remaining singular-vector frames are drawn by
Gaussian QR. We form $F=A\Omega$ with Gaussian $\Omega$, without power
iteration, and compute the true error $e=\norm{(I-P_F)A}_F$ from explicit
residual blocks.

\begin{figure}[t]
\centering
\includegraphics[width=0.7\linewidth]{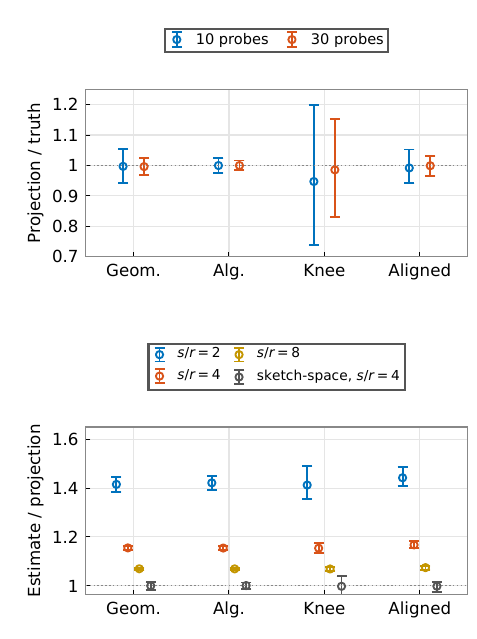}
\caption{Accuracy at $r=128$ across four matrix families. Top:
$\eta_{\mathrm{exact}}/e$ over $200$ Gaussian samples for $\ell=10,30$.
Bottom: $\eta_{\mathrm{fast}}/\eta_{\mathrm{exact}}$ over $200$ fitting
sketches for $s/r=2,4,8$, together with
$\eta_{\mathrm{small}}/\eta_{\mathrm{exact}}$ at $s=4r$; here $\ell=10$,
$q=4$, and $F,W$ are fixed. Markers are medians and bars are empirical
10th--90th percentiles.}
\label{fig:accuracy}
\end{figure}

Figure~\ref{fig:accuracy} separates variation in the basic probe estimate
$\eta_{\mathrm{exact}}/e$ from inflation due to fitting,
$\eta_{\mathrm{fast}}/\eta_{\mathrm{exact}}$. At $r=128$ each setting uses
$200$ draws: the upper panel varies $G$ at fixed $A,F$, and the lower varies
$S$ at fixed $A,F,G$. Six independently constructed candidate spaces per
family were also tested.

The median full-space inflation is $1.413$--$1.442$ across the four
families at $s=2r$, $1.154$--$1.167$ at $s=4r$, and $1.069$--$1.074$ at
$s=8r$. These values are close to the Gaussian RMS prediction
$c(s,r)$ in \eqref{eq:inflation-factor}, despite the sparse sketches.
The additional candidate spaces gave similar inflation. Among $5800$
ordinary fits there were no solve failures or observed violations of
$\eta_{\mathrm{fast}}\ge\eta_{\mathrm{exact}}$. The sketch-space
estimate $\eta_{\mathrm{small}}$ of Section~\ref{sec:small-residual} has median ratio to the exact
probe between $0.998$ and $1.001$ at $s=4r$, but falls below it in
$97$--$110$ of the $200$ draws per family.

Two deliberately poor sketches show why the location of the residual
evaluation matters. For the aligned family, fix $r=128$, $s=512$, and
$F,W$, and draw $200$ sketches of each type: sparse signs with $q=1$, and
uniform sampling of $512$ rows without replacement, scaled by
$\sqrt{2048/512}$. The median full-space/probe ratios are $4.21$ and
$31.5$, whereas the sketch-space/probe ratios are $0.760$ and approximately
$6\times10^{-14}$. The sketch-space estimate is below the exact probe in
all $400$ fits. The row sketch misses much of the active coordinate space;
the compressed problem can be fitted almost exactly while a large residual
remains outside it. These fits use a rank-revealing solver, so the example
isolates a failure of the sketch geometry. For rank-deficient sketched
problems, the numerical correction in \eqref{eq:small-residual} uses the
detected rank of $SF$ in place of $\rho$; all ordinary tests use $\rho=r$.

An estimate that exceeds the exact \emph{probe} need not exceed the
\emph{true} error. For the knee spectrum with $\ell=10$, the exact probe
and full-space estimate fall below $e$ in $123$ and $64$ of $200$ draws;
with $\ell=30$, the counts are $109$ and $31$. The confidence multiplier
in Theorem~\ref{thm:one-sided} is therefore necessary for certification.

\subsection{The cost of avoiding orthogonalization}

\begin{figure}[t]
\centering
\includegraphics[width=0.96\linewidth]{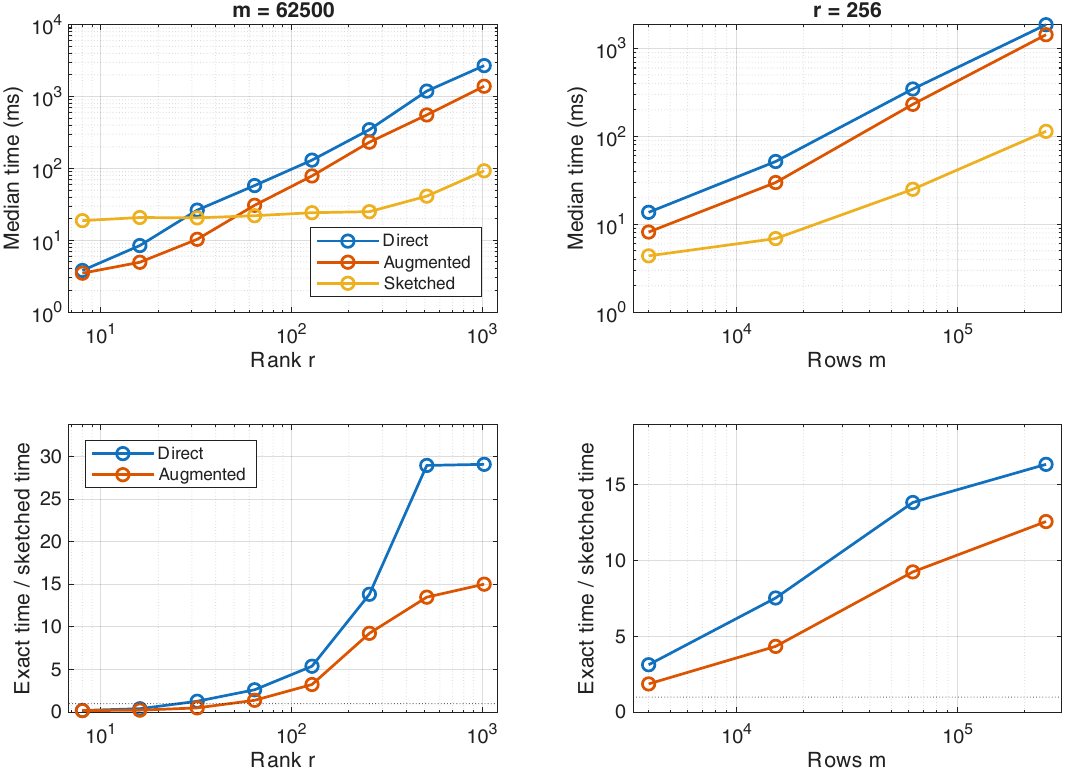}
\caption{Cost of checking a candidate with $F,W$ given. Top: median times
for explicit-Q projection, augmented QR, and the full-space sketched
certificate, varying $r$ at $m=62{,}500$ (left) or $m$ at $r=256$ (right).
Bottom: exact-check time divided by sketched-check time. The shared cost
of obtaining $W=AG$ is excluded; $\ell=10$, $s=4r$, $q=4$.}
\label{fig:timing}
\end{figure}

We now isolate the check cost with $F\in\RR^{m\times r}$ and
$W\in\RR^{m\times\ell}$ available. For these timing inputs, $F$ is
standard Gaussian and $W=FZ/\sqrt r+0.1H$, with independent Gaussian
$Z,H$ of compatible dimensions. We use two exact methods. The direct method
computes a thin QR of $F$ and forms $W-Q(Q^TW)$. The augmented method
computes a QR of $[F\;W]$ and reads the residual norm from the trailing
triangular block. For the sketched method we time steps 2 to 4 of
Algorithm~\ref{alg:fast}, including drawing $S$, applying it to $F,W$,
solving the small problem, and evaluating the full-space residual. Figure~\ref{fig:timing} uses nine timed repetitions.

At $m=62{,}500$, augmented QR is faster than sketching at $r=32$,
but sketching is faster at $r=64$. Its advantage over augmented QR
reaches a factor of $9.25$ at $r=256$ and $15.01$ at $r=1024$.
At the latter rank the small solve accounts for $24.38$ of the $92.76$ ms
check time. The crossover depends on the machine and implementation.

\subsection{Fast operator applications and sampled columns}
\label{sec:fft-certification}

The cost of checking a candidate is of particular interest when the
candidate itself is inexpensive to construct. For instance, sampling
columns of $A$ can be very cheap, but a sample may miss a localized
feature of the matrix. We would then like to assess the quality of the
particular columns selected, at a cost commensurate with that of
obtaining them.

To illustrate this situation and include the cost of acquiring $W$, we use a
matrix-free operator on a periodic $N\times N$ grid, with $N\in \{250,500\}$
and $m=n=N^2$. Let $A=M_b D M_b$, where $M_b$ denotes pointwise
multiplication by $b$ and $D$ is the negative imaginary part of a damped
periodic Helmholtz resolvent, with Fourier multiplier
\[
d_\nu=\frac{\sigma}{\Delta_\nu^2+\sigma^2},\qquad
\Delta_\nu=4\pi^2|\nu|^2-(80\pi)^2,\qquad \sigma=8(2\pi)^2.
\]
The two weights are
\[
\begin{split}
b_0(x,y)&=1+0.3\sin(2\pi x)\cos(4\pi y)+0.2\cos(6\pi x),\\
b_1(x,y)&=1+100\exp\!\left(-\frac{(x-1/2)^2+(y-1/2)^2}{2(0.03)^2}\right).
\end{split}
\]
The operator is real symmetric and positive definite. The nonconstant
weight couples Fourier modes, while block applications require only FFTs
and pointwise multiplication.

We construct $F$ either as $A\Omega$ with Gaussian $\Omega$, or as
$A(:,J)$ with uniformly sampled columns. If $h$ is the inverse FFT of
$d_\nu$, then the entries of a sampled column are
$A_{xy}=b_xh_{x-y}b_y$, with periodic grid indices. Thus forming each
column costs $O(m)$ after one kernel FFT, which is included in the
acquisition time. For each grid, the sampled sets are prefixes of one
fixed random permutation. These examples assess particular candidates;
they do not estimate success probabilities for column sampling.
The probe sample is $W=AG$ with independent Gaussian $G$.

Ground truth is computed without forming $A$. An FFT-based autocorrelation
of $b^2$ evaluates
\[
\norm{A}_F^2=\sum_t h_t^2\sum_x b_x^2b_{x-t}^2.
\]
For a thin QR factorization $F=QR$, symmetry then gives
\[
\norm{(I-QQ^T)A}_F^2=\norm{A}_F^2-\norm{AQ}_F^2,
\]
with $AQ$ obtained through the FFT operator. These reference calculations
are outside the timings. Table~\ref{tab:fft-certificate} reports selected
cases for $b_0$, with the actual relative error and the pointwise 95\%
bound $\tau_{10,0.05}\eta_{\mathrm{fast}}/\norm{A}_F$ from a single
fitting sketch. Timings use twelve repetitions, with a new fitting sketch
each time and fixed $F,W$. Generation of Gaussian inputs and column
indices is excluded; applications of $A$ and construction of sampled
columns are included where indicated.

\begin{table}[htbp]
\centering
\footnotesize
\setlength{\tabcolsep}{3.2pt}
\begin{tabular}{r rr rrr rr}
\toprule
 & \multicolumn{2}{c}{Relative error} &
 \multicolumn{3}{c}{Time, including $W$ (ms)} &
 \multicolumn{2}{c}{QR / full-space} \\
\cmidrule(lr){2-3}\cmidrule(lr){4-6}\cmidrule(lr){7-8}
$r$ & Actual & Bound & QR & Full-space & Sketch-space &
Incl.\ $W$ & Incl.\ $F,W$ \\
\midrule
\multicolumn{8}{l}{$250\times 250$ grid; Gaussian $F=A\Omega$} \\
256 & 0.1067 & 0.2039 & 246.3 & 35.8 & 30.0 & 6.87 & 1.70 \\
512 & 0.0369 & 0.0689 & 572.3 & 53.2 & 40.2 & 10.76 & 1.88 \\
\addlinespace[2pt]
\multicolumn{8}{l}{$250\times 250$ grid; Sampled columns $F=A(:,J)$} \\
256 & 0.1066 & 0.2044 & 248.4 & 35.3 & 29.5 & 7.03 & 4.48 \\
512 & 0.0381 & 0.0739 & 559.4 & 50.6 & 39.4 & 11.06 & 5.89 \\
\addlinespace[2pt]
\multicolumn{8}{l}{$500\times 500$ grid; Gaussian $F=A\Omega$} \\
1024 & 0.0129 & 0.0239 & 7873.5 & 376.2 & 265.9 & 20.93 & 2.42 \\
2048 & 0.0046 & 0.0087 & 23904.9 & 902.5 & 730.3 & 26.49 & 3.14 \\
\addlinespace[2pt]
\multicolumn{8}{l}{$500\times 500$ grid; Sampled columns $F=A(:,J)$} \\
1024 & 0.0138 & 0.0253 & 7909.3 & 361.8 & 262.5 & 21.86 & 7.86 \\
2048 & 0.0051 & 0.0095 & 23700.9 & 928.7 & 763.4 & 25.52 & 10.64 \\
\bottomrule
\end{tabular}
\caption{The FFT operator with weight $b_0$, $\ell=10$, $s=4r$, and
$q=4$. QR denotes the augmented exact check; full-space and sketch-space
refer to $\eta_{\mathrm{fast}}$ and $\eta_{\mathrm{small}}$. All three
times include acquiring $W$. The bound uses only the full-space estimate.
The last column also charges candidate construction to both methods.
None of these costs includes a final orthogonal factorization.}
\label{tab:fft-certificate}
\end{table}

At $N=250$ the actual relative errors of both rank-$256$ candidates
slightly exceed $0.1$, whereas at $r=512$ both the errors and the bounds
are below this tolerance. For the Gaussian candidate at $N=500$, $r=2048$,
sketching accelerates the check, including acquisition of $W$, by a
factor of $26.49$. Including construction of $F$ reduces this to $3.14$.

For the sampled columns, more of the saving survives when we include
the cost of constructing $F$. At $N=250$, $r=512$, construction and
checking together cost $613.2$ ms with augmented QR and $104.2$ ms with
sketching. The Gaussian candidate with the sketched check costs $596.0$
ms in total. Using the sketched check for both candidates, we thus save a
factor of more than five by sampling columns. Checking those same columns
by augmented QR would consume the entire saving.

With the localized weight $b_1$, the sampled columns give appreciably
larger errors at a given rank. At $N=250$, $r=128$, their relative error
is $0.0377$, compared with $0.00671$ for the Gaussian candidate.

Even so, the extra columns can be worth acquiring. For instance, the
sampled columns at $r=256$ and the Gaussian candidate at $r=64$ give
nearly identical bounds, $0.0260$ and $0.0263$, respectively. With the
sketched check, construction and checking cost $61.9$ ms for the sampled
columns and $96.9$ ms for the Gaussian candidate. With augmented QR the
comparison is reversed, at $269.2$ ms and $107.3$ ms, respectively.
At higher accuracy the sampled columns are less competitive. Their error
is still $0.0060$ at $r=1024$, while the Gaussian candidate attains
$0.0027$ already at $r=256$.

\subsection{Repeated checks}\label{sec:repeated-experiments}

When the candidate space grows in steps, incremental QR supplies an
orthonormal basis at each check. We therefore compare costs both for
identifying a satisfactory candidate and for returning a basis. We
compare a fixed sequence of checks with a search that stops at the
first acceptance.

Using the $250\times250$ FFT operator, we next grow candidates in blocks
of $32$ columns, up to $r=512$ and $J=16$ checks. We consider Gaussian
candidates with weight $b_0$ and uniformly sampled columns with weight
$b_1$, using $25$ independent paths for each construction and each probe
count $\ell=10,30$. The entire nested candidate sequence is independent
of the shared validation matrix $G$. For stopping at a fixed tolerance,
Proposition~\ref{prop:repeated} therefore permits the single-check multipliers
$\tau_{10,0.05}\approx1.5931$ and $\tau_{30,0.05}\approx1.2737$
throughout each path. The exact and full-space rules then have probability
at most $0.05$ of ever accepting a candidate above the tolerance. The
experiments use the full-precision quantiles.

The exact baseline maintains a QR basis by two block projection passes
and a thin QR of each new block; its probe residual is updated using only
the new basis columns. The sketched methods either draw a fresh
$4r$-row sketch at each check or reuse a single $2048$-row sketch and
append its products with the new columns. The cached full-space method
solves the small normal equations anew by Cholesky. For the sketch-space
estimate we instead update a small QR of $SF$ and its probe residual.
To isolate the cost of evaluating the residual, we also used the
same small QR update with a full-space residual. This gave the same
stopping decisions as the Cholesky variant and similar check costs.
The principal saving in the sketch-space method thus comes from
avoiding the product $FN_{\mathrm{sk}}$.

Multiplying
$\eta_{\mathrm{small}}$ by the same $\tau$ gives an empirical stopping
rule, without the sketch-independent guarantee of the full-space
certificate.

\begin{table}[htbp]
\centering
\small
\caption{Median costs over $25$ complete $16$-check paths for the
FFT operator with weight $b_0$ and Gaussian candidates. Check costs include fitting-sketch
setup and its application to $W$, but exclude construction of $F$ and
acquisition of $W$. The last two columns include both, together with a
final QR for the sketched routes; incremental QR already supplies $Q$.}
\label{tab:repeated}
\begin{tabular}{l rr rr}
\toprule
 & \multicolumn{2}{c}{Checks (s)} & \multicolumn{2}{c}{Through final $Q$ (s)} \\
\cmidrule(lr){2-3}\cmidrule(lr){4-5}
Method & $\ell=10$ & $\ell=30$ & $\ell=10$ & $\ell=30$ \\
\midrule
Incremental QR & 1.031 & 1.070 & 1.640 & 1.699 \\
Fresh sketch, full-space estimate & 0.475 & 0.560 & 2.350 & 2.447 \\
Cached sketch, full-space estimate & 0.181 & 0.243 & 2.064 & 2.154 \\
Cached sketch, sketch-space estimate & 0.074 & 0.079 & 1.853 & 1.884 \\
\bottomrule
\end{tabular}
\end{table}

Table~\ref{tab:repeated} fixes all paths at $16$ checks to separate
check cost from stopping-rank effects. With ten probes, reusing the
sketch reduces the cost of the full-space checks from $0.475$ to
$0.181$ s. Incremental QR is fastest overall when a final basis is required.

We also stop at the first accepted candidate, with relative tolerance
$0.1$ for Gaussian candidates and $b_0$, and $0.05$ for sampled columns
and $b_1$. Table~\ref{tab:stopping} reports the cumulative costs at each
method's own stopping rank, including a final thin QR when required.
All five variants accepted on every one of the $100$ candidate/probe
paths, with no false acceptances observed. The cached full-space method
needed at most one additional block of $32$ columns relative to the
exact check. The fresh sketch usually needed one additional block.
The sketch-space rule agreed with the exact check on $99$ paths
and stopped one block later on the remaining path.

\begin{table}[htbp]
\centering
\small
\caption{Median stopping ranks and costs over $25$ paths per configuration.
Exact denotes incremental QR; full-space and sketch-space use a cached
fitting sketch. The Checks column includes sketch setup, its application
to $W$, and all checks through acceptance. Candidate adds construction of
$F$ and acquisition of $W$. Basis also includes the final QR for the sketched
routes; the exact method already supplies $Q$. Costs are measured at
each method's own stopping rank and summed within each path before
taking medians.}
\label{tab:stopping}
\begin{tabular}{r l r rrr}
\toprule
 & & & \multicolumn{3}{c}{Time (ms)} \\
\cmidrule(lr){4-6}
$\ell$ & Method & Rank & Checks & Candidate & Basis \\
\midrule
\multicolumn{6}{l}{\emph{Gaussian candidates, $b_0$, tolerance $0.1$}} \\
10 & Exact & 384 & 706.9 & 1169.1 & 1169.1 \\
 & Full-space & 416 & 124.8 & 682.3 & 1288.1 \\
 & Sketch-space & 384 & 53.6 & 500.8 & 1068.3 \\
\addlinespace[2pt]
30 & Exact & 320 & 610.2 & 1014.8 & 1014.8 \\
 & Full-space & 352 & 141.0 & 651.9 & 1143.4 \\
 & Sketch-space & 320 & 47.1 & 438.7 & 943.1 \\
\midrule
\multicolumn{6}{l}{\emph{Sampled columns, $b_1$, tolerance $0.05$}} \\
10 & Exact & 160 & 232.6 & 266.4 & 266.4 \\
 & Full-space & 160 & 37.8 & 103.2 & 261.1 \\
 & Sketch-space & 160 & 25.4 & 55.1 & 212.8 \\
\addlinespace[2pt]
30 & Exact & 128 & 189.0 & 239.9 & 239.9 \\
 & Full-space & 128 & 45.1 & 112.0 & 236.3 \\
 & Sketch-space & 128 & 24.7 & 71.1 & 195.4 \\
\bottomrule
\end{tabular}
\end{table}

Speedups in this subsection are medians of ratios for matching paths.
Across the four configurations in Table~\ref{tab:stopping}, the cached
full-space method reduces the cost of checking by factors of about
$4.2$--$6.2$. Including candidate construction and probe acquisition,
the factors are about $1.6$--$2.6$. When a final orthonormal basis is
required, incremental QR is faster for Gaussian candidates, while the
two routes are essentially tied for sampled columns. The sketch-space
method retains a modest advantage over incremental QR in all four cases,
at the risk illustrated in Section~\ref{sec:accuracy}.

\subsection{Certification before completing QB}

An additional practical comparison starts with $F=A\Omega$ constructed
but its QB factorization unfinished. Here $A$ is a dense square standard
Gaussian matrix. The completed-QB workflow forms $F=QR$ and $B=Q^TA$,
then evaluates $\norm{W-Q(BG)}_F/\sqrt\ell$, without forming the dense
matrix $QB$. Table~\ref{tab:qb} compares this workflow with augmented QR
and sketching, starting from the same $A,F,G,W$. It measures the value of
certification before completion; forming $Q^TA$ is not required by the
efficient exact projection check.

\begin{table}[htbp]
\centering
\small
\caption{Median times in milliseconds over eight repetitions, with $F,W$
already formed. Completed QB includes QR of $F$, formation of $B=Q^TA$,
and evaluation through $Q(BG)$. The last column is the incremental probe
cost if $Q,B$ already exist. The common probe-acquisition cost is excluded
($16.26$ ms in the last row).}
\label{tab:qb}
\begin{tabular}{rr rrrr}
\toprule
$n$ & $r$ & Completed QB & Augmented QR & Sketched & Apply existing QB \\
\midrule
2000 & 32 & 2.25 & 0.33 & 0.99 & 0.08 \\
4000 & 64 & 16.67 & 2.79 & 1.90 & 0.31 \\
4000 & 128 & 22.20 & 3.14 & 2.55 & 0.38 \\
7500 & 256 & 172.21 & 16.01 & 6.68 & 1.46 \\
\bottomrule
\end{tabular}
\end{table}

In the largest case, sketching is $25.77$ times faster than completing
QB and $2.40$ times faster than augmented QR. If both factors already
exist, applying the QB probe costs only $1.46$ ms, less than the sketched
route. Avoiding factor completion and avoiding tall orthogonalization
are distinct savings.

\FloatBarrier
\paragraph{Generalized Nystr\"om and CUR.}
The rearrangements in Section~\ref{sec:oblique} evaluate the same estimator
from available data. With $m=7500$, $r=128$, and width-to-height ratios
$1$, $4$, and $16$, the conventional cross-CUR residual evaluations took
about $0.95$, $2.98$, and $10.24$ ms, compared with about $0.34$ ms when
$W(I,:)$ was reused. Submillisecond timings varied noticeably, so the
precise ratios should not be overinterpreted. The square generalized
Nystr\"om case was essentially tied at $1.2$ ms for either evaluation
order. The estimates agreed to rounding accuracy. These comparisons
exclude approximation construction and probe acquisition.

\section{Conclusions}\label{sec:discussion}

We have described techniques for estimating the Frobenius-norm error
of a low-rank approximation to a matrix $A$, often before the factors
in the approximation have been fully computed. Our principal concern
has been the situation where a tall matrix $F\in\RR^{m\times r}$ has
been constructed, and we wish to assess how well $\Range(F)$ captures
$\Range(A)$. By combining the familiar randomized certificate of
accuracy with a sketched least-squares solve, we obtain an estimate
without having to orthogonalize $F$. With a suitable fast sketch, the
$O(mr^2)$ cost of orthogonalization is replaced by nearly $O(mr)$ work
plus the cost of solving a small least-squares problem. For generalized
Nystr\"om and CUR approximations, computational savings can be obtained
by rearranging products and reusing available samples.

A key observation is that the cheap error estimate
$\eta_{\mathrm{fast}}$ necessarily satisfies
$\eta_{\mathrm{fast}}\geq\eta_{\mathrm{exact}}$,
regardless of the quality of the least-squares sketch (where
$\eta_{\mathrm{exact}}$ is the standard randomized certificate of accuracy).
Thus Gaussian  probing controls the
risk of accepting an inaccurate approximation, while sketch quality
controls how pessimistic the estimate is. This allows us to use very
sparse sketches even when worst-case embedding bounds are weak.
Furthermore, when testing a nested sequence of candidate spaces against
a fixed tolerance, the same confidence multiplier suffices throughout
the sequence under the hypotheses of Proposition~\ref{prop:repeated}.

The numerical experiments demonstrate that the cost of error estimation
can often be reduced by an order of magnitude or more. The savings are
particularly attractive when matrix-vector products with $A$ are
inexpensive, or when several error checks are required as the candidate
space grows. In the latter case, additional savings can be obtained by
reusing the fitting sketch. If an orthonormal basis is ultimately
required, the cost of computing it can offset much of the gain.

An inexpensive check is particularly useful when the quality of a
candidate space is hard to predict. One can afford to try a simple
construction, such as uniform column sampling, and check the particular
space obtained. If the bound is too large, one may improve the fit,
enlarge the candidate space, or try a different range finder.

\subsection*{Acknowledgements}
The work reported was supported by the Office of Naval Research (N00014-18-1-2354), the National Science Foundation (DMS-2313434 and DMS-1952735), the Department of Energy ASCR (DE-SC0022251), and the EPSRC grant EP/Y030990/1.

\subsection*{Use of generative AI}
In preparing this article, the authors used generative AI tools
(ChatGPT and Codex from OpenAI, and Claude from Anthropic) to assist
with mathematical analysis, software development, numerical
experimentation, and the preparation of the manuscript.
The authors take full responsibility for its contents.

\providecommand{\bysame}{\leavevmode\hbox to3em{\hrulefill}\thinspace}
\providecommand{\MR}{\relax\ifhmode\unskip\space\fi MR }
\providecommand{\MRhref}[2]{\href{http://www.ams.org/mathscinet-getitem?mr=#1}{#2}
}
\providecommand{\href}[2]{#2}
\makeatletter
\renewcommand{\@biblabel}[1]{#1.}
\makeatother

\enlargethispage{\baselineskip}

\end{document}